\documentclass[a4paper,12pt]{article}

\usepackage[top=2.25cm,bottom=2.25cm,left=2.25cm,right=2.25cm]{geometry}
\usepackage{amsmath,amsthm,amsfonts}
\usepackage[OT1]{fontenc}
\usepackage{txfonts}
\usepackage[numbers,sort&compress]{natbib}

\providecommand{\IfFormatAtLeastTF}[3]{#3}
\IfFormatAtLeastTF{2020/10/01}{%
  \IfFileExists{hyperref.sty}{%
    \usepackage[hidelinks,bookmarksnumbered=true]{hyperref}
    \hypersetup{pdftitle={MaxCut in H-free graphs and Chowla's cosine problem},
      pdfauthor={Qinghou Zeng}}}{}
}{}
\providecommand{\href}[2]{#2}
\providecommand{\phantomsection}{}

\allowdisplaybreaks
\numberwithin{equation}{section}
\newtheorem{theorem}{Theorem}[section]
\newtheorem{lemma}[theorem]{Lemma}
\newtheorem{proposition}[theorem]{Proposition}
\newtheorem{corollary}[theorem]{Corollary}
\newtheorem{conjecture}[theorem]{Conjecture}
\newtheorem{question}[theorem]{Question}
\theoremstyle{remark}
\newtheorem{remark}[theorem]{Remark}

\newenvironment{romanitems}{%
  \renewcommand{\theenumi}{\textup{(\roman{enumi})}}%
  \begin{list}{\theenumi}{\usecounter{enumi}%
    \setlength{\topsep}{4pt}\setlength{\itemsep}{2pt}}%
}{\end{list}}

\newcommand{\reservepaperlines}[1]{%
  \par\penalty-100\relax
  \ifdim\dimexpr\pagegoal-\pagetotal\relax<#1\baselineskip\relax
    \newpage
  \fi}

\DeclareMathOperator{\sur}{sp}
\DeclareMathOperator{\tr}{tr}
\DeclareMathOperator{\MaxCut}{mc}
\newcommand{\F}{\mathbb F}
\newcommand{\R}{\mathbb R}
\newcommand{\T}{\mathbb T}
\newcommand{\Z}{\mathbb Z}
\newcommand{\Nset}{\mathcal N}
\newcommand{\av}{\bar d}
\newcommand{\norm}[1]{\lVert #1\rVert}
\newcommand{\trans}{\mathsf T}
\newcommand{\arxiv}[1]{\href{https://arxiv.org/abs/#1}{arXiv:#1}}

\begin{document}

\title{MaxCut in $H$-free graphs and Chowla's cosine problem}
\author{Qinghou Zeng\footnote{Center for Discrete Mathematics, Fuzhou University, Fuzhou, Fujian 350003, China. Research supported by National Key R\&D Program of China (Grant No.~2023YFA1010202) and National Natural Science Foundation of China (Grant No.~12371342). Email: zengqh@fzu.edu.cn.}}
\date{}
\maketitle

\begin{abstract}
For a graph $G$ with $m$ edges, let $\MaxCut(G)$ denote the maximum
number of edges crossing a bipartition of $V(G)$ and define the surplus
of $G$ by $\sur(G)=\MaxCut(G)-m/2$. We disprove a conjecture of Alon,
Bollob\'as, Krivelevich and Sudakov on maximum cuts in \mbox{$H$-free} graphs by showing that: 
for every $\varepsilon>0$ and every sufficiently large $m$, there is an integer $k=k(\varepsilon)\ge3$ 
such that there exists a \mbox{$K_k$-free} graph $G$ with exactly $m$ edges
and \mbox{$\sur(G)=O_\varepsilon(m^{2/3+\varepsilon})$}.
We also prove that the average degree $\av$ and
least adjacency eigenvalue $\lambda$ of every \mbox{$K_k$-free} graph
satisfy $\av=O(k^2\lambda^4)$. Applying this inequality, we prove that
\mbox{$\sur(G)=\Omega_H(m^{5/8+\varepsilon_H})$} for every
\mbox{$H$-free} graph $G$, where $\varepsilon_H>0$ depends only on $H$. 
Adapting the symmetry argument in our spectral proof, we obtain the lower bound
\mbox{$-\min_{x\in\R}\sum_{a\in S}\cos(ax)=\Omega(|S|^{1/3})$}
in Chowla's cosine problem for every finite nonempty set $S$ of positive integers.
\end{abstract}



\section{Introduction}\label{sec:intro}

All graphs are finite, simple and undirected. A graph $G$ is
\emph{$H$-free} if it contains no subgraph isomorphic to $H$. Write
$n=|V(G)|$, $m=e(G)$ and $\av=\av(G)=2m/n$ when $n\ge1$.
For $X\subseteq V(G)$, let $e_G(X,V(G)\setminus X)$ count the edges
with exactly one endpoint in $X$. The maximum cut size of $G$ is
\[
 \MaxCut(G)=\max_{X\subseteq V(G)} e_G(X,V(G)\setminus X).
\]
A uniformly random cut has expected size $m/2$. The \emph{surplus}
$\sur(G)=\MaxCut(G)-m/2$ measures the gain over this expectation.
Edwards~\cite{Edwards73,Edwards75} proved the sharp bound
$\sur(G)\ge(\sqrt{8m+1}-1)/8$, with equality for complete graphs of
odd order. 

Erd\H os~\cite{Erdos} and Lov\'asz asked how much more one can
guarantee for triangle-free graphs.
Shearer~\cite{Shearer} proved that every triangle-free graph $G$ has
surplus $\Omega(\sum_{v\in V(G)}\sqrt{d_G(v)})$. Poljak and Tuza~\cite{PT}
also studied this problem, and Alon~\cite{Alon96} determined the
sharp order $m^{4/5}$. For odd $\ell\ge5$, following work of Zeng and
Hou~\cite{ZH} and Fox, Himwich and Mani~\cite{FHM}, Glock, Janzer and
Sudakov~\cite{GJS} proved the bound $\Omega_\ell(m^{(\ell+1)/(\ell+2)})$
for $C_\ell$-free graphs. A construction of Alon and Kahale~\cite{AK}
shows that this exponent is best possible. Alon, Bollob\'as, Krivelevich
and Sudakov~\cite{ABKS}, Alon, Krivelevich and Sudakov~\cite{AKS}
and Deng, Hou, Lin and Zeng~\cite{DHLZ} obtained related bounds for
graphs with forbidden short cycles or sparse neighbourhoods.

How much can one gain by excluding an arbitrary fixed graph $H$?
Alon, Bollob\'as, Krivelevich and Sudakov~\cite{ABKS} showed that
every $H$-free graph with $m$ edges has surplus $\Omega_H(m^{1/2+\varepsilon_H})$ for
some $\varepsilon_H>0$. It suffices to consider forbidden cliques,
since every $H$-free graph is $K_k$-free for $k\ge\max\{3,|V(H)|\}$.

For $K_k$-free graphs with $k\ge3$, Carlson et al.~\cite{Carlson}
used the semidefinite rounding method of Goemans and
Williamson~\cite{GW} to obtain the exponent $1/2+1/(4k-8)$.
Balla, Janzer and Sudakov~\cite{BJS} and Juliano~\cite{Juliano}
studied related bounds in terms of the Lov\'asz theta function and the
vector chromatic number. The following results due to Glock, Janzer and Sudakov~\cite{GJS} is impressive.

\begin{theorem}[Glock, Janzer and Sudakov~\cite{GJS}]\label{thm:gjs}
For every fixed $k\ge3$, every $K_k$-free graph $G$ satisfies
\[
 \sur(G)=\Omega_k\left(\max\left\{
 m^{(k+1)/(2k-1)},\ \frac{\av^{\,k-1}}{n^{k-3}}\right\}\right).
\]
\end{theorem}

The exponent $(k+1)/(2k-1)$ tends to $1/2$ as $k$ grows.
Can one obtain a fixed power gain over $\sqrt m$ for every forbidden
graph $H$, allowing only the implicit constant to depend on $H$?

Balla, Hambardzumyan and Tomon~\cite{BHT} showed that if the clique
number $\omega(G)$ is $o(\sqrt m)$, then $\sur(G)/\sqrt m\to\infty$.
In a major breakthrough, Jin, Milojevi\'c, Tomon and Zhang~\cite{JMTZ} first obtained a power gain
over $\sqrt m$ when $\omega(G)<m^{1/2-\delta}$ for fixed $\delta>0$.
Using the connection between positive discrepancy and eigenvalues
studied in~\cite{JMTZ,RST}, Janzer, Tomon and Yip~\cite{JTY} obtained
a surplus of at least $m^{0.55-o(1)}$ for $K_k$-free graphs with $k$
fixed. This was further improved by Yip~\cite{Yip}.

\begin{theorem}[Yip~\cite{Yip}]\label{thm:yip}
For every fixed $k\ge3$, every $K_k$-free graph $G$ with $m$ edges satisfies
\[
 \sur(G)=\Omega_k(m^{0.614-o_k(1)}).
\]
\end{theorem}

Yip~\cite{Yip} also reports an exponent of $0.616$ by numerical
optimization, who notes that the equiangular lines constructed by
de Caen~\cite{Caen} suggest a barrier at $5/8$ for his method.

\subsection{The conjecture and our counterexample}

Alon, Bollob\'as, Krivelevich and Sudakov~\cite{ABKS} observed that
the random graph $G(n,1/2)$ typically has surplus of order $m^{3/4}$.
Excluding any fixed odd cycle forces a strictly larger exponent.
In 2003, they proposed the following conjecture.

\begin{conjecture}[Alon, Bollob\'as, Krivelevich and Sudakov~\cite{ABKS}]\label{conj:abks}
For every graph $H$, there exist constants $c_H,\eta_H>0$ such that
every $H$-free graph $G$ with $m\ge1$ edges satisfies
\[
 \sur(G)\ge c_H m^{3/4+\eta_H}.
\]
\end{conjecture}

Our first result refutes Conjecture~\ref{conj:abks} even with $\eta_H=0$.

\begin{theorem}\label{thm:upper}
For every $\varepsilon>0$, there is an integer $k=k(\epsilon)\ge3$ such that for
every sufficiently large $m$ there exists a $K_k$-free graph $G$ with
exactly $m$ edges and
\[
 \sur(G)=O_\varepsilon(m^{2/3+\varepsilon}).
\]
One may take $\log k=O(\varepsilon^{-4})$ as $\varepsilon\downarrow0$.
\end{theorem}

For any fixed $0<\varepsilon<1/12$, this gives surplus $o(m^{3/4})$
with bounded clique number. We first construct regular graphs with
surplus exponent arbitrarily close to $2/3$, then take disjoint unions
to prescribe the edge count.

Let $A$ be the adjacency matrix of $G$, with eigenvalues
$\lambda_1(G)\ge\cdots\ge\lambda_n(G)=\lambda_{\min}(G)$.
The spectral bounds of Delorme and Poljak~\cite{DP} and Mohar and
Poljak~\cite{MP} relate the size of a cut to the eigenvalues of the
graph. A sign vector $\xi$ determines a cut of size
$\tfrac12\sum_{uv\in E(G)}(1-\xi_u\xi_v)$. Since $\|\xi\|_2^2=n$,
the Rayleigh quotient gives
\begin{equation}\label{eq:spectral-cut}
 \sur(G)=-\frac14\min_{\xi\in\{-1,1\}^{V(G)}}\xi^{\trans}A\xi
 \le \frac n4|\lambda_{\min}(G)|.
\end{equation}
For a $d$-regular graph, $m=nd/2$, so the right-hand side of
\eqref{eq:spectral-cut} is $o(m^{3/4})$ precisely when
\[
 |\lambda_{\min}(G)|=o\big((d^3/n)^{1/4}\big).
\]
The two-sided eigenvalue bound $O(\sqrt d)$ for nonprincipal
eigenvalues, familiar from the study of clique-free pseudorandom
graphs~\cite{Alon94,BIP,HIV,SSV}, does not suffice here, since
$(d^3/n)^{1/4}=\sqrt d\,(d/n)^{1/4}$.
Glock, Janzer and Sudakov~\cite{GJS} suggested looking for strongly
regular graphs with a small least eigenvalue in absolute value.
The regular graphs in Proposition~\ref{prop:examples} satisfy this
condition even though $\lambda_2/\sqrt d\to\infty$. For these graphs,
\eqref{eq:spectral-cut} is sharp up to an absolute factor.



\subsection{The least eigenvalue and a lower bound for MaxCut}

By Theorem~\ref{thm:upper}, no exponent greater than $2/3$ works for
all fixed forbidden graphs. Our lower bound uses an estimate for the
least eigenvalue that holds in every induced subgraph.

\reservepaperlines{7}
\begin{theorem}\label{thm:lower}
Let $G$ be a $K_k$-free graph with $m$ edges and average degree $\av$,
where $k\ge3$. Then
\begin{romanitems}
\item\label{part:spectral}
$\av\le16k^2|\lambda_{\min}(G)|^4$, and
\item\label{part:surplus}
$\sur(G)=\Omega_k\big(m^{(5k-7)/(8k-13)}\big)$.
\end{romanitems}
\end{theorem}

In Section~\ref{sec:spectral} we prove part~\ref{part:spectral} by
symmetrizing a Schur product and weighting vertex sequences.
For $m>0$, let $R$ be the maximum average degree of an induced subgraph.
Applying part~\ref{part:spectral} to induced subgraphs, we deduce in
Section~\ref{sec:transfer} that
\[
 \sur(G)\ge\frac{cm}{\sqrt{k}\,R^{3/4}}\ge
 \frac{c\,m^{5/8}}{2^{3/8}\sqrt{k}}
\]
for an absolute $c>0$, since $R\le\sqrt{2m}$. Combining the first
inequality with the second bound in Theorem~\ref{thm:gjs} on a subgraph of
average degree $R$ gives part~\ref{part:surplus}.

The exponent $(5k-7)/(8k-13)=5/8+9/(64k-104)$ improves on the first
term of Theorem~\ref{thm:gjs} for $k\ge6$, agrees with it for $k=5$ and is
weaker for $k=3,4$. Taking $k=\max\{3,|V(H)|\}$ gives
$\sur(G)=\Omega_H(m^{5/8+\varepsilon_H})$ for every $H$-free graph,
with $\varepsilon_H=9/(64k-104)$. Let $\alpha_*$ be the supremum
of all $\alpha$ for which $\sur(G)=\Omega_H(m^\alpha)$ holds for
every fixed $H$ and every $H$-free graph $G$.
Theorems~\ref{thm:upper} and~\ref{thm:lower} give
$5/8\le\alpha_*\le2/3$.

\subsection{Clique number and the least eigenvalue}\label{sec:clique-intro}

\begin{question}[Jin, Milojevi\'c, Tomon and Zhang~{\cite[Question~12.1]{JMTZ}}]\label{ques:jmtz}
For fixed $0<\gamma<1/2$, how small can $\omega(G)$ be if
$|\lambda_{\min}(G)|=\Theta(\av^\gamma)$ as $\av\to\infty$?
\end{question}

For $m>0$, we have $\omega(G)\ge2$. Taking $k=\omega(G)+1\le
3\omega(G)/2$ in Theorem~\ref{thm:lower}\ref{part:spectral} gives
\begin{equation}\label{eq:clique-bound}
 \omega(G)\ge\frac{\sqrt{\av}}{6|\lambda_{\min}(G)|^2}.
\end{equation}
This gives a polynomial bound in Question~\ref{ques:jmtz} for $\gamma<1/4$.
For $1/3\le\gamma<1/2$ we vary the slopes in Theorem~\ref{thm:upper}.

\begin{proposition}\label{prop:clique-scale}
Let $0<\gamma<1/2$ be fixed. Consider sequences of graphs with
$\av\to\infty$ and $|\lambda_{\min}(G)|=\Theta(\av^\gamma)$.
\begin{romanitems}
\item\label{case:small} If $0<\gamma<1/4$, every such sequence satisfies
$\omega(G)=\Omega(\av^{1/2-2\gamma})$.
\item\label{case:endpoint} If $\gamma=1/3$, there is such a sequence of
regular graphs with $\omega(G)\to\infty$ and $\omega(G)=\av^{o(1)}$.
\item\label{case:large} If $1/3<\gamma<1/2$, there is such a sequence of
regular graphs with $\omega(G)=O_\gamma(1)$.
\end{romanitems}
\end{proposition}

Jin, Milojevi\'c, Tomon and Zhang~\cite{JMTZ} proved the stronger bound
$\omega(G)\ge\av^{1-4\gamma}$ when $0<\gamma<1/10$,
$|\lambda_{\min}(G)|\le\av^\gamma$ and $\av$ is sufficiently large.
At $\gamma=1/3$, part~\ref{case:endpoint} shows that no positive power
of $\av$ is forced. It remains to determine whether the clique number
can stay bounded at this endpoint and whether polynomial growth is
necessary for $1/4\le\gamma<1/3$.

\subsection{MaxCut and Chowla's cosine problem}
For circulant graphs the least eigenvalue is determined by a cosine sum.
On $\T=\R/(2\pi\Z)$ with Haar probability measure, put
\[
 f_S(x)=\sum_{a\in S}\cos(ax),\qquad
 K(S)=-\min_{x\in\T}f_S(x),\qquad
 \kappa(s)=\inf_{|S|=s}K(S),
\]
where $S$ ranges over sets of $s\ge1$ positive integers.
For an integer $p>2\max S$, let $G_p$ be the Cayley graph of
$\Z/p\Z$ with generators $S\cup(-S)$. As observed by Jin, Milojevi\'c,
Tomon and Zhang~\cite{JMTZ}, the eigenvalues of $G_p$ are
$2f_S(2\pi j/p)$ for $0\le j<p$. Thus
$\lambda_{\min}(G_p)\to-2K(S)$ as $p\to\infty$.
By Corollary~\ref{cor:grid}, $K(S)$ determines the limiting surplus
per vertex up to a factor of two.

If $S=\{1,\ldots,s\}$, then $\{0,\ldots,s\}$ is a clique in $G_p$.
To obtain a bound independent of the clique number, we adapt the
symmetry of Lemma~\ref{lem:schur} to triples on $\T$ with sum zero.

Chowla~\cite{Chowla52} asked, jointly with Ankeny, whether
$\kappa(s)\to\infty$.
M.~Uchiyama and S.~Uchiyama~\cite{Uchiyama} answered this question
using a result of Cohen~\cite{Cohen} on Littlewood's $L^1$ problem.
Indeed, since $f_S$ has mean zero,
\begin{equation}\label{eq:L1}
 \norm{f_S}_1=2\int_{\T}\max\{-f_S,0\}\le 2K(S).
\end{equation}
After a quantitative improvement by Roth~\cite{Roth}, the solutions
of Littlewood's problem by Konyagin~\cite{Konyagin} and independently
by McGehee, Pigno and Smith~\cite{MPS} gave $\kappa(s)=\Omega(\log(2s))$.
Bourgain~\cite{BourgainCos} obtained a superlogarithmic bound and
Ruzsa~\cite{Ruzsa} proved $\kappa(s)\ge\exp(c\sqrt{\log s})$ for large $s$.
Jin, Milojevi\'c, Tomon and Zhang~\cite{JMTZ} and Sanders~\cite{Sanders}
studied analogues in discrete abelian groups. Mercer~\cite{Mercer}
investigated the problem by finite searches.

Jin, Milojevi\'c, Tomon and Zhang~\cite{JMTZ} and Bedert~\cite{Bedert}
independently obtained the first polynomial lower bounds.
The former used a spectral argument to obtain the exponent
$1/10-o(1)$, which Yip~\cite{Yip} improved to $1/6.43$.
Bedert~\cite{Bedert} later obtained $1/5-o(1)$ by an additive argument.
Shankar~\cite{ShankarFifth,ShankarQuarter} removed the $o(1)$ loss and then proved
$\kappa(s)=\Omega((s/\log(2s))^{1/4})$.
Correia~\cite{Correia} reports the log-free bound
$\kappa(s)=\Omega(s^{1/4})$.

For an upper bound, let $S$ consist of the positive differences of a
Sidon set $B$ of integers. Then $s=\binom{|B|}{2}$ and
$2f_S(x)=|\sum_{b\in B}e^{ibx}|^2-|B|$, so $K(S)\le|B|/2$.

\begin{conjecture}[Chowla~\cite{Chowla65}]\label{conj:chowla}
As $s\to\infty$, we have $\kappa(s)=\Omega(\sqrt{s})$.
\end{conjecture}

Bu et al.~\cite{Bu} obtained $\kappa(s)\le(1/2+o(1))\sqrt{s}$ for all
large $s$. The prime-square construction recorded by Zhang~\cite{ZhangCos}
refutes Conjecture~\ref{conj:chowla}, giving $\kappa(s)=o(\sqrt{s})$ along an
unbounded sequence. Correia~\cite{Correia} reports the bound
$\kappa(s)=O(\sqrt{s}/(\log s)^{2^{-35}})$ for all large $s$.

Write $K=K(S)$ and $L=\norm{f_S}_1$. The negative part of $2f_S$
has integral $L$ and maximum $2K$.
Bu et al.~\cite{Bu} proved $s=O(K^3L^2)$, and
Shankar~\cite{ShankarQuarter} proved $s=O(KL^3\log(4K))$.
Our estimate is linear in $K$ and quadratic in $L$.

\begin{theorem}\label{thm:cos}
Every nonempty finite set $S$ of positive integers satisfies
\[
 |S|=O\big(K(S)\norm{f_S}_1^2\big).
\]
In particular, $K(S)=\Omega(|S|^{1/3})$.
\end{theorem}

This raises the exponent in the lower bound for $\kappa(s)$ from $1/4$ to $1/3$.
Fej\'er averaging transfers a weighted form of Theorem~\ref{thm:cos}
to cuts in $G_p$.

\begin{corollary}\label{cor:grid}
Let $S$ be as in Theorem~\ref{thm:cos}, $s=|S|$, $M=\max S$ and $p>2M$ an integer.
Put $x_j=2\pi j/p$, $K_p=-\min_{0\le j<p}f_S(x_j)$ and
$L_p=p^{-1}\sum_{j=0}^{p-1}|f_S(x_j)|$. For the Cayley graph
$G_p$ of $\Z/p\Z$ with generators $S\cup(-S)$ we have
\[
 \frac{pK_p}4\le\sur(G_p)\le\frac{pK_p}2.
\]
There is an absolute constant $C>2$ such that whenever $p\ge CM$,
\[
 s=O(K_pL_p^2),\qquad K_p=\Omega(s^{1/3}),\qquad
 \sur(G_p)=\Omega(p s^{1/3}).
\]
For fixed $S$ the limit $\sigma(S)=\lim_{p\to\infty}\sur(G_p)/p$
exists and satisfies $K(S)/4\le\sigma(S)\le K(S)/2$.
\end{corollary}

The power bounds can fail for $p>2M$ alone. For $S=\{1,\ldots,s\}$
and $p=2s+1$, the graph $G_p$ is complete and $K_p=1/2$.
The limit assertion gives $\inf_{|S|=s}\sigma(S)=\Theta(\kappa(s))$.

\section{The construction and its spectrum}\label{sec:construction}

The proof of Theorem~\ref{thm:upper} rests on the following family
of regular graphs. We start with disjoint independent sets, called
\emph{fibres}, and join each pair of distinct fibres by a perfect
matching. Each fibre is assigned a label called its \emph{slope}.
The key feature of the construction is that adding fibres of new
slopes increases the degree without weakening our bound on
$|\lambda_{\min}|$. Throughout this section and the next, $s$ denotes a dimension.

\begin{proposition}\label{prop:examples}
Let $r,s$ be integers satisfying
\begin{equation}\label{eq:params}
 4\le s<r,\qquad (s+1)(s+2)>6r .
\end{equation}
For every sufficiently large power $q$ of two, put
\[
 B=q^r,\qquad h=q^{r-s},\qquad n=hqB^2,\qquad d_q=hB^2-1 .
\]
There is a $d_q$-regular graph $G_q$ of order $n$ with
$\omega(G_q)\le 2^{O(r^2)}$ such that
\begin{align*}
 \frac{n(B-1)}4&\le\sur(G_q)\le\frac{n|\lambda_{\min}(G_q)|}4\le\frac{n(2B+1)}4\;\;\text{and}\;\;
 (h-2)B-1\le\lambda_2(G_q)\le hB+1 .
\end{align*}
The implied constant in the clique bound is absolute.
\end{proposition}

For each of the $h$ slopes, there are $B^2$ fibres of size $q$. 
This gives the stated order and degree, since every vertex has exactly one neighbor in each other fibre. 
We have $|\lambda_{\min}(G_q)|=\Theta(B)$, $\lambda_2(G_q)=(1+o(1))hB$
and $d_q=(1+o(1))hB^2$. These regular graphs satisfy the spectral condition in
Section~\ref{sec:intro} since
\[
 \frac{|\lambda_{\min}(G_q)|}{(d_q^3/n)^{1/4}}
 =\Theta\left(\frac{q^{1/4}}{\sqrt h}\right)=o(1)
 \qquad (h\ge q).
\]
For example, $r=9$ and $s=6$ give $n=q^{22}$, $d_q=q^{21}-1$,
$m=\Theta(q^{43})$ and $\sur(G_q)=\Theta(q^{31})=\Theta(m^{31/43})$.

\begin{proof}[\normalfont\bfseries Proof of Theorem~\ref{thm:upper} from Proposition~\ref{prop:examples}]
Write $m_q=e(G_q)$. Since $m_q=nd_q/2=\Theta(q^{6r+1-2s})$ and
$\sur(G_q)=\Theta(nB)=\Theta(q^{4r+1-s})$, we have
\[
 \sur(G_q)=\Theta(m_q^\alpha),\qquad
 \alpha=\frac{4r+1-s}{6r+1-2s}
        =\frac23+\frac{s+1}{3(6r+1-2s)}.
\]
Take $r=\max\{9,\lceil\varepsilon^{-2}\rceil\}$ and
$s=\lfloor\sqrt{6r}\rfloor$. Then $4\le s<r$ and $(s+1)^2>6r$,
so \eqref{eq:params} holds. Since $6r+1-2s>4r$,
$\alpha-2/3<1/\sqrt r\le\varepsilon$. By Proposition~\ref{prop:examples}
we can choose $k\ge3$ exceeding all clique numbers in the family,
with $\log k=O(r^2)=O(\varepsilon^{-4})$ as $\varepsilon\downarrow0$.

Since $m_{2q}/m_q\to 2^{6r+1-2s}$, choose a power of two $q_0$ such
that Proposition~\ref{prop:examples} holds and $2\le m_{2q}/m_q\le C_r$
for all powers of two $q\ge q_0$. Starting with $m$ edges to allocate,
repeatedly take a copy of $G_q$ for the largest power of two $q\ge q_0$
with $m_q$ at most the remainder. Once the remainder is below $m_{q_0}$,
add that many isolated edges. We need fewer than $C_r$ copies
of each $G_q$, since the remainder at that stage is below $m_{2q}$.
The disjoint union is $K_k$-free. By additivity of surplus and geometric
growth of the $m_q$, its surplus is
$O_r(1+\sum_{q:\,m_q\le m}m_q^\alpha)=O_\varepsilon(m^{2/3+\varepsilon})$.
\end{proof}

We now turn to the proof of Proposition~\ref{prop:examples}.
Using additive characters, we obtain spectral bounds that hold
for every choice of the cubic form, the additive map and the slopes.
We exploit this freedom to bound the clique number in
Section~\ref{sec:interpolation}.

\subsection{Perfect matchings over finite fields}

Fix $r,s$ as in Proposition~\ref{prop:examples} and put
$F=\F_q$, $E=\F_{q^r}$ and $B=|E|$. View $E$ as an $r$-dimensional
$F$-space $V$ with the symmetric nondegenerate dot product
$\langle x,y\rangle$ in a fixed basis. Products and quotients in $E$
are field operations. Dimensions, affine spans, lines and planes of
slopes are over $F$ unless specified otherwise. In both fields,
squaring is an automorphism, so square roots are unique and additive.

We define matchings on all slopes in $E$. The spectral estimates hold
for arbitrary choices of the maps below and any nonempty set of slopes.

Let $C$ be a homogeneous cubic on $V$ and write $\Gamma_t(x)$ for the
coefficient of $T$ in $C(x+Tt)$. This is linear in $t$ and quadratic in $x$.
Since $2=0$ and $3=1$ in $F$, substituting $T+\rho$ for $T$ and
comparing linear coefficients gives
\begin{equation}\label{eq:cubic-shift}
 \Gamma_t(x+\rho t)=\Gamma_t(x)+\rho^2 C(t)\qquad(\rho\in F).
\end{equation}
Let $P\colon\bigwedge_F^2 V\to E$ be an additive map. Thus $P$ need only
be $\F_2$-linear, whereas the exterior product is $F$-bilinear. In a basis
$e_1,\ldots,e_r$ of $V$, the coordinates of $x\wedge y$ in the basis
$e_i\wedge e_j$, $i<j$, are $x_i y_j+x_j y_i$. In particular,
$x\wedge y=y\wedge x$, and $x\wedge y=0$ precisely when $x,y$ are
linearly dependent.

On $E^3\times F$, the vertices $(i,c)$ with fixed $i=(t,u,v)\in E^3$
form an independent set called a fibre of slope $t$. Join distinct
fibres $i,i'$ by the perfect matching $c+c'=g_{ii'}$.
For $t=t'$ put $p=(u,v)$, $p'=(u',v')$ and take
\begin{equation}\label{eq:same-slope}
 g_{ii'}=1+\phi(p,p'),\qquad
 \phi(p,p')=\langle u,v'\rangle+\langle u',v\rangle .
\end{equation}
For $t\ne t'$ put
\begin{equation}\label{eq:cross-slope}
 \begin{gathered}
 S=t+t',\qquad z=(v+v')/S,\qquad M_{ii'}=S\wedge z,\qquad
 W=u+u'+P(M_{ii'}),\\
 g_{ii'}=\langle W,S\rangle^2+\langle W,z\rangle+C(S)+\sqrt{\Gamma_S(z)}.
 \end{gathered}
\end{equation}
Both rules are symmetric, with $S,z,W\in E$ and $g_{ii'}\in F$.
For fixed $C,P$ and nonempty $\mathcal T\subseteq E$, let $G(\mathcal T)$
be the subgraph induced by the fibres of slopes in $\mathcal T$.
For $h'=|\mathcal T|$ we have
\begin{equation}\label{eq:slope-parameters}
 |V(G(\mathcal T))|=h'qB^2,\qquad
 d_{G(\mathcal T)}(x)=h'B^2-1\quad (x\in V(G(\mathcal T))),
\end{equation}
since every vertex has one neighbour in each other fibre.

\subsection{Signed vectors on affine lines}

\begin{lemma}\label{lem:matching-spectrum}
For every choice of $C,P$ and every nonempty $\mathcal T\subseteq E$,
the graph $G=G(\mathcal T)$ with $h'=|\mathcal T|$ and $n=h'qB^2$ satisfies
\begin{align*}
 \frac{n(B-1)}4&\le\sur(G)\le\frac{n|\lambda_{\min}(G)|}4
                 \le\frac{n(2B+1)}4\;\;\text{and}\;\;
 (h'-2)B-1\le\lambda_2(G)\le h'B+1.
\end{align*}
In particular, $B-1\le|\lambda_{\min}(G)|\le2B+1$.
\end{lemma}

\begin{proof}[\normalfont\bfseries Proof]
Set $\chi(c)=(-1)^{\operatorname{Tr}_{F/\F_2}(c)}$ and
$\chi_a(c)=\chi(ac)$ for $a\in F$. The absolute trace is onto $\F_2$
since its defining polynomial is nonzero of degree $q/2<q$. Thus
$\chi_a$ is nontrivial for $a\ne0$, and the $q$ characters form an
orthogonal basis on $F$. The neighbour of $(i,c)$ in fibre $i'$ has
last coordinate $c+g_{ii'}$. Hence adjacency preserves the space of
functions $(i,c)\mapsto x_i\chi_a(c)$, acting by a block with zero
diagonal and off-diagonal entries $\chi_a(g_{ii'})$. For $a=0$ this
is $J-I$, where $J$ is the all-ones matrix.

For $a\ne0$ we adapt the construction of mutually unbiased bases
by Wocjan and Beth~\cite{WB} to represent the entries between slopes.
To $i=(t,u,v)$ assign the real unit vector on $E^2$ given by
\[
 \begin{aligned}
 w_i(x,y)&=B^{-1/2}\mathbf{1}_{\{y=a^{-1}tx+a^{-1/2}t^2+v\}}
                  \chi(\Psi_i(x)),\\
 \Psi_i(x)&=\Gamma_t(x)+\langle u+P(t\wedge(a^{-1}x)),x\rangle .
 \end{aligned}
\]
Within a slope the supports for different $v$ are disjoint. For equal $v$
the inner product is $B^{-1}\sum_{x\in E}\chi(\langle u+u',x\rangle)$,
which is $\mathbf{1}_{\{u=u'\}}$. Thus each slope gives an orthonormal basis.

For different slopes, equating the two expressions for $y$ gives
$a^{-1}Sx=a^{-1/2}S^2+v+v'$. Thus the lines meet at
$x=\sqrt a\,S+az$. At this point
\[
 t\wedge(a^{-1}x)+t'\wedge(a^{-1}x)
   =S\wedge(a^{-1/2}S+z)=S\wedge z.
\]
The $S\wedge S$ term disappears before applying $P$, since
$a^{-1/2}\in F$. We need only additivity of $P$. By
\eqref{eq:cubic-shift} and homogeneity of $\Gamma_S$,
\[
 \Psi_i(x)+\Psi_{i'}(x)=\Gamma_S(x)+\langle W,x\rangle
 =aC(S)+a^2\Gamma_S(z)+\sqrt a\,\langle W,S\rangle+a\langle W,z\rangle.
\]
The absolute trace is invariant under squaring and taking square
roots. Inside $\chi$ we may therefore replace $a^2\Gamma_S(z)$ by
$a\sqrt{\Gamma_S(z)}$ and $\sqrt a\,\langle W,S\rangle$ by
$a\langle W,S\rangle^2$. The resulting sum is $ag_{ii'}$, so
$w_i^{\trans}w_{i'}=B^{-1}\chi_a(g_{ii'})$.

Let $G_a$ be the Gram matrix of these vectors and let
$H_a=(\chi_a(\phi(p,p')))_{p,p'\in E^2}$. The block under consideration is
\[
 B(G_a-I)+\chi_a(1)\bigoplus_{t\in\mathcal T}(H_a-I).
\]
The first term vanishes within each slope and is bounded below by
$-BI$. Since $\phi$ is symmetric and nondegenerate, orthogonality gives
\[
 (H_a^2)_{p,p'}=\sum_{z\in E^2}\chi_a(\phi(p+p',z))
              =B^2\mathbf{1}_{\{p=p'\}}.
\]
Thus the second term has operator norm at most $B+1$, giving
$\lambda_{\min}(G)\ge-2B-1$ and the surplus upper bound
by \eqref{eq:spectral-cut}.

If $W_a$ has columns $w_i$, then $W_aW_a^{\trans}=h'I$ since each
slope gives an orthonormal basis. Hence $G_a=W_a^{\trans}W_a$ has
largest eigenvalue $h'$. The largest eigenvalue of each nontrivial
block thus differs from $B(h'-1)$ by at most $B+1$. The trivial block
has eigenvalues $h'B^2-1$ on the constants and $-1$ on their orthogonal
complement within that block. Taking the largest eigenvalue on the
orthogonal complement of the constants in the full space gives the
bounds on $\lambda_2(G)$.

For the lower bound on the surplus take $a$ with $\chi_a(1)=-1$ and assign the sign
$\chi_a(c+\langle u,v\rangle)$ to $(t,u,v,c)$. By~\eqref{eq:same-slope},
the product of the signs across an edge within a slope is
$-\chi_a(\langle u+u',v+v'\rangle)$. For each vertex the sum of these
products over its neighbours of the same slope is
\[
 -\sum_{(x,y)\in E^2\setminus\{(0,0)\}}\chi_a(\langle x,y\rangle)=-(B-1).
\]
Indeed, the sum over all $y$ vanishes unless $x=0$, when it equals $B$.
Reverse all signs on each slope independently with probability $1/2$.
Edges between slopes then contribute zero in expectation, so the
expected quadratic form is $-n(B-1)$. Thus $\sur(G)\ge n(B-1)/4$
and \eqref{eq:spectral-cut} gives $|\lambda_{\min}(G)|\ge B-1$.
\end{proof}

\subsection{A four-point relation in every large clique}

Within a single slope a clique has at most $2r+2$ vertices. Indeed, let
$p_0,\ldots,p_b$ be their pairs of labels $(u,v)$. Summing the matching
equations on the triangle $0,i,j$ gives $\phi(p_i+p_0,p_j+p_0)=1$
for $1\le i<j\le b$. As $\phi$ is alternating, the matrix of pairings
on these $b$ vectors is $J+I$ over $F$, of rank at least $b-1$ and at
most $2r$.

We now work in $G(E)$, the graph on all slopes. Choose one representative
$(t,u_t,v_t,c_t)$ for each slope used by a clique. For distinct represented slopes $a,b$, write
\[
 z_{ab}=(v_a+v_b)/(a+b),\qquad M_{ab}=(a+b)\wedge z_{ab}.
\]

\begin{lemma}\label{lem:rectangle}
Put $\ell=6r+5$ and $\delta=2^{-\binom{\ell}{2}}$. For every $C$
there exists an additive map $P$ with the following property for
every clique and every choice of representatives. Suppose the clique
uses at least $R=4\ell N\delta^{-3}$ slopes for some integer $N\ge4$,
and each affine plane contains fewer than $N$ of these slopes.
Then there are three noncollinear
represented slopes forming a set $Y$ and a set $X$ of $N$ represented
slopes outside the affine plane of $Y$ such that
\begin{equation}\label{eq:rectangle}
 M_{ab}+M_{ac}+M_{db}+M_{dc}=0\qquad(a,d\in X,\ b,c\in Y).
\end{equation}
\end{lemma}

\begin{proof}[\normalfont\bfseries Proof]
Fix $C$ and an ordered list of $\ell$ vertices with distinct slopes,
so all $\binom{\ell}{2}$ vectors $M_{ab}$ are fixed. Choose $P$ uniformly
among $\F_2$-linear maps. If the $M_{ab}$ are linearly independent
over $\F_2$, extend them to an $\F_2$-basis of $\bigwedge_F^2 V$.
The images of the basis vectors are mutually independent random
variables, each uniform on $E$. For each pair, $M_{ab}\ne0$ implies
that $S,z$ in~\eqref{eq:cross-slope} are linearly independent over $F$.
The map $w\mapsto(\langle w,S\rangle,\langle w,z\rangle)$ is then onto
$F^2$. Thus $\langle W,S\rangle^2+\langle W,z\rangle$ is uniform on $F$,
independently for all pairs. All other terms in the matching
conditions $c+c'=g_{ii'}$ are fixed, so the probability that the list
forms a clique is $q^{-\binom{\ell}{2}}$. The expected number of such lists
forming cliques is at most
\[
 q^{(3r+1)\ell-\binom{\ell}{2}}=q^{-\ell}<1,
\]
since $G(E)$ has $q^{3r+1}$ vertices. Fix $P$ for which no such list
forms a clique. The count included every list, so we may now choose
any clique and any representatives, even depending on $P$.
Among any $\ell$ representatives some nonempty subset of pairs has
its $M_{ab}$ summing to zero. This choice of $P$ works for all $N$.

Divide $R$ representatives into $\ell$ groups of size $b_0=4N\delta^{-3}$.
For each list taking one entry per group choose a dependence as above.
There are fewer than $\delta^{-1}$ nonempty sets of pairs of positions,
so a $\delta$ fraction or more of the lists share a dependence.
Select a pair occurring in it. By averaging, fix all other entries so
that at least $\delta b_0^2$ pairs $(a,b)$ satisfy the dependence.
It then reads $M_{ab}=f(a)+g(b)$, since each other term involves at
most one free entry.

View these pairs as the edges of a bipartite graph $G_0$. Draw three independent
uniform vertices from the second side. By convexity their expected
number of common neighbours is
\[
 \sum_{a}\big(d_{G_0}(a)/b_0\big)^3\ge b_0\delta^3=4N .
\]
The first two draws coincide with probability $1/b_0$. If they are
distinct, their line contains at most $N-1$ choices for the third draw,
by the plane hypothesis. Thus collinear triples, including repetitions,
contribute at most $b_0(N/b_0)=N$ to the expectation.
Some noncollinear triple $Y$ has at least $3N$ common neighbours.
Discard the points in its affine plane and take any $N$ remaining
neighbours as $X$. On $X\times Y$ the identity $M_{ab}=f(a)+g(b)$
gives \eqref{eq:rectangle} by cancellation in characteristic two.
\end{proof}

\subsection{Quadratic rigidity}

\begin{lemma}\label{lem:rigidity}
Let $Y=\{b_1,b_2,b_3\}$ be noncollinear, and let $X$ have affine
dimension at least four with $X\cap\operatorname{aff}(Y)=\varnothing$.
If the labels $v_t$ satisfy \eqref{eq:rectangle}, then for some
$\alpha\in F$ and $\beta,\gamma\in E$,
\[
 v_t=\alpha t^2+\beta t+\gamma\qquad(t\in X\cup Y).
\]
\end{lemma}

\begin{proof}[\normalfont\bfseries Proof]
Fix distinct $b,c\in Y$. For the exterior product calculation alone,
use an $F$-basis $e_1,\ldots,e_r$ of $E$ with $e_1=b+c$, keeping
the bilinear form fixed. For $u=\sum_i u_i e_i$ put $L_u=\sum_i u_i Z_i$
in $F[Z_1,\ldots,Z_r]$. For $a\in X$ consider
\[
 Q_a=L_{a+b}L_{z_{ab}}+L_{a+c}L_{z_{ac}}.
\]
Its coefficients of $Z_iZ_j$ for $i<j$ are the exterior coordinates
of $M_{ab}+M_{ac}$, independent of $a$ by~\eqref{eq:rectangle}.
To recover the square terms, observe that
$Q_a(e_1,\ldots,e_r)=v_b+v_c$ by multiplication in $E$. Thus if
$Q_a-Q_d=\sum_i h_i Z_i^2$, then $\sum_i h_i e_i^2=0$. Taking square
roots gives $\sum_i\sqrt{h_i}\,e_i=0$. Since $\sqrt{h_i}\in F$ and the
$e_i$ form an $F$-basis, all $h_i$ vanish. Hence the $Q_a$ coincide as
formal polynomials.

Write a bar for the substitution $Z_1=0$. The common polynomial becomes
\[
 \overline Q_a=\overline L_{a+b}\,\overline L_{z_{ab}+z_{ac}}.
\]
The $a+b$ span a space of dimension at least four, since their differences
span the direction space of $X$. The kernel of $u\mapsto\overline L_u$
is $F(b+c)$, so the first factors span a space of dimension at least
three. Three independent forms can be made coordinate variables. A
polynomial of degree at most two divisible by all three is zero.
No $a\in X$ lies on the line through $b,c$, so every first factor
is nonzero. Cancelling it gives
\[
 z_{ab}+z_{ac}\in F(b+c)
 \qquad(a\in X,\ b,c\in Y,\ b\ne c).
\]

Now fix $a\in X$. The vectors $p_i=a+b_i$ are independent, since
$a$ lies outside the plane of $Y$. Since $b_i+b_j=p_i+p_j$, we have
$z_{ab_i}+z_{ab_j}=\rho_{ij}(p_i+p_j)$ for some $\rho_{ij}\in F$.
Adding the three equations and comparing the coefficients of the $p_i$
shows that all three $\rho_{ij}$ equal a common $\alpha_a$.
Thus $z_{ab_i}=\alpha_a b_i+\kappa_a$ for a fixed $\kappa_a\in E$.
The polynomial $f_a(T)=v_a+(a+T)(\alpha_a T+\kappa_a)$ takes the value
$v_a$ at $a$ and $v_{b_i}$ at $b_i$ for $1\le i\le3$. The latter
three values determine a unique polynomial of degree at most two
over $E$, so all $f_a$ coincide and their quadratic coefficient lies in $F$.
\end{proof}

\subsection{Eliminating the additive map}

Suppose $v_x=\alpha x^2+\beta x+\gamma$ on $X$ as in Lemma~\ref{lem:rigidity}. For
distinct $x,y\in X$ we have $z_{xy}=\alpha(x+y)+\beta$ and
$M_{xy}=(x+y)\wedge\beta$ because $\alpha\in F$. Put
\[
 u_x^*=u_x+P(x\wedge\beta),\qquad
 c_x^*=c_x+\langle u_x^*,\beta\rangle+\sqrt{\Gamma_x(\beta)} .
\]
Now $W=u_x^*+u_y^*$ in~\eqref{eq:cross-slope}. With
$b_{xy}=\langle u_x^*+u_y^*,x+y\rangle$ and
$R_{xy}=C(x+y)+b_{xy}^2$, equations~\eqref{eq:cubic-shift}
and~\eqref{eq:cross-slope} give
\[
 c_x^*+c_y^*=C(x+y)+b_{xy}^2+\alpha b_{xy}+\alpha\sqrt{C(x+y)}
            =R_{xy}+\alpha\sqrt{R_{xy}} .
\]
If $\alpha=0$, set $L(z)=z$ and $d_x=c_x^*$. Otherwise square and
divide by $\alpha^2$, taking $L(z)=z+\alpha^{-2}z^2$ and
$d_x=(c_x^*/\alpha)^2$. In both cases $L$ is additive, $L'=1$ and
$L(R_{xy})=d_x+d_y$ without any need for injectivity.
Splitting $b_{xy}^2$ into two squares and setting
\[
 p_x(Z)=d_x+L\big(\langle u_x^*,x+Z\rangle^2\big)
\]
gives
\begin{equation}\label{eq:kernel-match}
 L(C(x+y))=p_x(y)+p_y(x)\qquad(x,y\in X).
\end{equation}
This also holds for $x=y$. Each $p_x$ has degree at most four and all
its first derivatives vanish. Its coefficients may depend arbitrarily
on $x$.

\section{Interpolation and the clique bound}\label{sec:interpolation}
By \eqref{eq:kernel-match}, for each $y\in X$ the map $x\mapsto p_x(y)$
on $X$ agrees with a polynomial of degree at most six. We recover its
derivative using the same coefficients for every $y$, then use the
resulting identity on $X$ to control second derivatives in $y$.

Identify $V$ with $F^r$ in fixed coordinates. We work with formal
polynomials. Write $\partial_v f(x)$ for the coefficient of $T$ in
$f(x+Tv)$ and $df_x$ for the linear functional $v\mapsto\partial_v f(x)$.
Higher derivatives are successive first derivatives. The next two
lemmas hold over any finite field $F$ of order $q$.

\subsection{Interpolation by point evaluations}

\begin{lemma}\label{lem:jacobian-zeros}
Let $D\ge1$ be an integer and let $\mathcal P$ be a finite family of
polynomials of total degree at most $D$ in $r$ variables over $F$. For $1\le j\le r$, the number
of common zeros in $F^r$ at which the Jacobian has rank at least $j$
is $O_{r,D}(q^{r-j})$.
\end{lemma}

\begin{proof}[\normalfont\bfseries Proof]
Replacing the family by a basis of its span preserves common zeros and
Jacobian ranks and leaves at most $\binom{r+D}{D}$ equations. Choose
$j$ equations and $j$ variables witnessing a nonzero minor, and fix the
remaining variables. There are $O_{r,D}(q^{r-j})$ such choices. It
remains to bound the number of zeros with invertible Jacobian of a
system $f=(f_1,\ldots,f_j)$ in $j$ variables.

For each such zero $a$, telescope from $a$ to $Z$ by changing the
coordinates one at a time. The difference at step $i$ is divisible by
$Z_i-a_i$. Using the quotient vector as column $i$ gives a polynomial matrix
$B_a$ with entries of degree at most $D-1$ and
\[
 f(Z)-f(a)=B_a(Z)(Z-a),\qquad B_a(a)=\operatorname{Jac} f(a).
\]
Thus $\det B_a$ is nonzero at $a$ and zero at every other zero $b$,
since $B_a(b)(b-a)=0$. The determinants are linearly independent by
evaluation. Their degrees are at most $j(D-1)$, so there are at most
$\binom{jD}{j}$ of them.
\end{proof}

\begin{lemma}\label{lem:interpolation}
Fix integers $1\le s<r$ and $D\ge1$. Let $\mathcal L$ be the space of all
polynomials of total degree at most $D$ in $r$ variables over $F$.
Set $M=\dim\mathcal L=\binom{r+D}{D}$ and $N=M^2+1$.
For all sufficiently large $q$ in terms of $r,D$ there is a set
$\mathcal A\subset F^r$ of size $q^{r-s}$ with the following property. For every $X\subseteq\mathcal A$
of size at least $N$ there are a point $x\in X$ and an $s$-dimensional
subspace $U\le F^r$ satisfying both conditions below.
\begin{romanitems}
\item\label{part:interp-one} For each $v\in U$ there are $a_t\in F$, $t\in X$, such that
\[
 \partial_v f(x)=\sum_{t\in X}a_t f(t)
 \qquad\text{for every $f\in\mathcal L$.}
\]
\item\label{part:interp-two} If $f\in\mathcal L$ vanishes on $X$ and
$df_x=0$, then
\[
 \partial_u\partial_w f(x)=0\qquad(u,w\in U).
\]
\end{romanitems}
In particular, every such $X$ has affine dimension at least $s$.
\end{lemma}

\begin{proof}[\normalfont\bfseries Proof]
For each subspace $I\le\mathcal L$ fix a basis and let $J(Z)$ be
its Jacobian matrix. For $0\le j\le r$ let $\mathcal S_j$ consist of
the basis polynomials and all minors of order $j+1$ of $J(Z)$, if any.
A common zero of $I$ at which $J$ has rank $j$ is a common zero
of $\mathcal S_j$. Differentiating these minors will control second
derivatives of polynomials in $I$.

Let $\mathcal B_I$ be the union over $j$ of the common zeros of
$\mathcal S_j$ at which the Jacobian of $\mathcal S_j$ has rank at least
$r-s+1$. All equations have degree at most $\max\{D,r(D-1)\}$, so
Lemma~\ref{lem:jacobian-zeros} gives $|\mathcal B_I|\le c_{r,D}q^{s-1}$.
Choose $\mathcal A$ uniformly among the $q^{r-s}$-element subsets of
$F^r$. For $q$ large enough that $q^{r-s}\ge N$, the probability that
$\mathcal A$ contains any $N$ prescribed distinct points is
\[
 \prod_{i=0}^{N-1}\frac{q^{r-s}-i}{q^r-i}\le q^{-sN}.
\]
Padding a basis with zeros to length $M$ gives at most $q^{M^2}$
choices for $I$. Thus
\[
 \Pr\bigl(\exists\, I:\ |\mathcal A\cap\mathcal B_I|\ge N\bigr)
 \le q^{M^2}(c_{r,D}q^{s-1})^N q^{-sN}=c_{r,D}^N q^{-1}.
\]
For large $q$ this is below one. Fix $\mathcal A$ meeting every
$\mathcal B_I$ in fewer than $N$ points.

Now let $X\subseteq\mathcal A$ with $|X|\ge N$ and take
$I=\ker(\operatorname{ev}_X\colon\mathcal L\to F^X)$.
Choose $x\in X\setminus\mathcal B_I$ and put $j=\operatorname{rank}J(x)$.
At this common zero of $\mathcal S_j$, the enlarged Jacobian contains
the rows of $J(x)$ and has rank at most $r-s$. Fix an $s$-dimensional
subspace $U$ of its kernel for both assertions.

For every $v\in U$ the functional $f\mapsto\partial_v f(x)$ vanishes on $I$. It therefore
factors through evaluation on $X$, and extending the resulting functional
to $F^X$ proves part~\ref{part:interp-one}. If a linear form $\varphi$
vanishes on $X-x$, applying this identity to $\varphi(Z-x)$ gives
$\varphi(v)=0$ for all $v\in U$. Hence $U\subseteq\operatorname{span}_F(X-x)$.

Now take $f\in I$ with $df_x=0$ and $u,w\in U$. Choose basis polynomials
$f_1,\ldots,f_j$ with independent differentials at $x$ and directions
$w_1,\ldots,w_j$ with $\partial_{w_l}f_i(x)=\delta_{il}$. Put
$f_{j+1}=f$, $w_{j+1}=w$ and form
\[
 H(Z)=\det\bigl(\partial_{w_l}f_i(Z)\bigr)_{1\le i,l\le j+1}.
\]
This matrix is $A_0J(Z)W_0$, where $A_0$ records the coefficients
of the $f_i$ in the fixed basis of $I$ and $W_0$ has columns $w_l$.
Both matrices are constant. By Cauchy--Binet, $H$ is a linear combination
of the minors in $\mathcal S_j$ (zero if none exist), so
$\partial_u H(x)=0$ by the choice of $U$.

At $x$ the matrix is $\operatorname{diag}(I_j,0)$, since $df_x=0$ and
$J(x)w=0$. Only the bottom right cofactor is nonzero, and it equals one.
Differentiating the determinant therefore gives
\[
 0=\partial_u H(x)=\partial_u\partial_w f(x).
\]
This proves part~\ref{part:interp-two}, including the case $j=0$ when $H=\partial_w f$.
\end{proof}

\subsection{The cubic obstruction}

Return to characteristic two. For a homogeneous cubic $C$ its third
derivative $T(u,v,w)=\partial_u\partial_v\partial_w C$ is a constant
alternating trilinear form. Indeed, monomials with a repeated index
contribute zero, and $Z_iZ_jZ_k$ for $i<j<k$ contributes the determinant
on the corresponding three coordinates, since signs coincide in
characteristic two.

\begin{lemma}\label{lem:cubic-obstruction}
Under the hypotheses of Proposition~\ref{prop:examples}, for all
sufficiently large $q$ there is a homogeneous cubic $C$ consisting only
of square-free monomials in the fixed coordinates, whose third derivative
does not vanish identically on $U^3$ for any $s$-dimensional subspace $U\le V$.
\end{lemma}

\begin{proof}[\normalfont\bfseries Proof]
Choose the coefficients of the square-free cubic monomials independently
and uniformly in $F$ and set the others to zero. Those coefficients are
exactly the values $T(e_i,e_j,e_k)$ for $i<j<k$, so $T$ is uniform on
the space of alternating trilinear forms. Restriction to a fixed $s$-space
is onto by basis extension. Thus the probability of vanishing there is
$q^{-\binom s3}$. There are at most $\binom rs q^{s(r-s)}$ such spaces,
by choosing $s$ pivot columns in a basis matrix and making them the
identity. By \eqref{eq:params} the union bound suffices because
\[
 \binom s3-s(r-s)=\frac{s}{6}\big((s+1)(s+2)-6r\big)>0.
\]
\end{proof}

\begin{proof}[\normalfont\bfseries Proof of Proposition~\ref{prop:examples}]
Choose $C$ by Lemma~\ref{lem:cubic-obstruction} and then $P$ by
Lemma~\ref{lem:rectangle}. Apply Lemma~\ref{lem:interpolation} with $D=6$
and $N=\binom{r+6}{6}^2+1$. Let $\mathcal A$ be the resulting set of $h=q^{r-s}$ slopes and put
$G_q=G(\mathcal A)$. Its order and degree follow from
\eqref{eq:slope-parameters}, and its spectral and surplus bounds from
Lemma~\ref{lem:matching-spectrum}.

Every $N$ points of $\mathcal A$ have affine dimension at least $s\ge4$.
In particular, each affine plane contains fewer than $N$ of them.
If a clique uses at least $R=4\ell N\delta^{-3}$ slopes, with $\ell,\delta$
as in Lemma~\ref{lem:rectangle}, that lemma gives $X,Y$ satisfying
\eqref{eq:rectangle}. The set $X$ has affine dimension at least four and
misses the plane of the noncollinear triple $Y$. Lemma~\ref{lem:rigidity}
and the change of labels therefore give~\eqref{eq:kernel-match} on $X$.

Fix $x,U$ given by Lemma~\ref{lem:interpolation} for $X$.
For $y\in X$, the polynomial $g_y(Z)=L(C(Z+y))+p_y(Z)$ has degree at
most six and satisfies $g_y(t)=p_t(y)$ for every $t\in X$ by
\eqref{eq:kernel-match}, including $t=y$. We differentiate $g_y$
formally, allowing arbitrary dependence of $p_t$ on its index.

For fixed $v\in U$, the coefficients $a_t$ in Lemma~\ref{lem:interpolation}\ref{part:interp-one}
represent the derivative on the whole space $\mathcal L$, so they
work for all $g_y$ simultaneously. Since $L'=1$ and $dp_y=0$, we get
\[
 \partial_v C(x+y)=\partial_v g_y(x)
 =\sum_{t\in X}a_t g_y(t)=\sum_{t\in X}a_t p_t(y)\qquad(y\in X).
\]
Consequently the polynomial
\[
 F_v(Z)=\partial_v C(x+Z)+\sum_{t\in X} a_t p_t(Z)
\]
vanishes on $X$ and has degree at most four. Its full differential
at $x$ vanishes as well. Indeed, $dp_t=0$ for all $t$, and for every
$w\in V$,
\[
 \partial_w F_v(x)=\partial_w\partial_v C(x+x)
 =\partial_w\partial_v C(0)=0,
\]
since the second derivatives of a homogeneous cubic are linear forms.
Thus $F_v\in\mathcal L$ satisfies the hypotheses of Lemma~\ref{lem:interpolation}\ref{part:interp-two}
at the same point $x$ and for the same subspace $U$, giving
\[
 0=\partial_u\partial_w F_v(x)=T(u,w,v)\qquad(u,w\in U).
\]
As $v$ was arbitrary in $U$, this contradicts our choice of $C$.

Each slope contributes at most $2r+2$ vertices. Thus
\begin{equation}\label{eq:clique-constant}
 \omega(G(\mathcal A))<M_r:=(2r+2)R
 =4(2r+2)(6r+5)N\,2^{3\binom{6r+5}{2}}.
\end{equation}
Here $M_r$ is independent of $q$ and is $2^{O(r^2)}$ since $N=O(r^{12})$.
\end{proof}

\section{The least eigenvalue and the clique number}\label{sec:spectral}
We prove Theorem~\ref{thm:lower}\ref{part:spectral} by weighting vertex
sequences and counting pairs of positions whose entries coincide or
are nonadjacent. We call such pairs \emph{bad}.

Assume $m>0$, as otherwise the assertion is immediate. Interlacing
with an edge gives $|\lambda_{\min}(G)|\ge1$. For
$\tau>|\lambda_{\min}(G)|$ put
\[
 M=A+\tau I,\qquad Q=M^{1/2},\qquad \rho=\tau^2-\tau .
\]
Then $M$ is positive definite and $M\circ M=M+\rho I$, where $\circ$
denotes entrywise multiplication. Write $\succeq$ for the positive
semidefinite order, $\langle X,Y\rangle=\tr(X^{\trans}Y)$ for the
Frobenius inner product and $\|\cdot\|_F$ for its norm. Let $\Nset$
consist of the ordered pairs of distinct nonadjacent vertices.

\subsection{A symmetrized Schur product}

Schur~\cite{Schur} proved that entrywise multiplication preserves
positive semidefiniteness. We symmetrize the corresponding tensor
product of Gram vectors.

\begin{lemma}\label{lem:schur}
For real square matrices of the same order,
\[
 \begin{pmatrix}X&U\\ U^{\trans}&V\end{pmatrix}\succeq0
 \quad\Longrightarrow\quad
 X\circ X\circ V+2X\circ U\circ U^{\trans}\succeq0.
\]
In particular,
\[
 0\le\sum_{i,j}X_{ij}^2V_{ij}+2\sum_{i,j}X_{ij}U_{ij}U_{ji}.
\]
\end{lemma}
\begin{proof}[\normalfont\bfseries Proof]
Take Gram vectors $a_i,y_i$ for the two blocks, so
$U_{ij}=\langle a_i,y_j\rangle$. The matrix on the right is the
Gram matrix of
$(a_i\otimes a_i\otimes y_i+a_i\otimes y_i\otimes a_i+
y_i\otimes a_i\otimes a_i)/\sqrt3$.
Testing on the all-ones vector gives the second assertion.
\end{proof}

\subsection{A bound on nonedges}

\begin{lemma}\label{lem:nonedge}
For every real diagonal matrix $D$,
$\sum_{(x,y)\in\Nset}(QDQ)_{xy}^2\le3\tau^3\|D\|_F^2$.
\end{lemma}
\begin{proof}[\normalfont\bfseries Proof]
We compare $T=QDQ$ with $MD$, which vanishes on $\Nset$.
In an orthonormal eigenbasis of $Q$ with eigenvalues $p_a>0$,
$D$ is symmetric. Set
\[
 H_{ac}=\frac{p_a-p_c}{\max\{p_a,p_c\}}D_{ac},\qquad
 U=MH,\quad V=H^{\trans}MH,\quad E=T-MD+U .
\]
Then $H$ is skew-symmetric and $E_{ac}=p_a(p_c-p_a)D_{ac}+p_a^2H_{ac}=-p_a(p_c-p_a)_+H_{ac}$,
where $z_+=\max\{z,0\}$. Since $H_{ac}=0$ for $p_a=p_c$ and
$|H_{ac}|\le|D_{ac}|$,
\begin{align*}
 2\|E\|_F^2
 &\le 2\sum_{p_a<p_c} p_a^2p_c^2 H_{ac}^2
 =\|QHQ\|_F^2=\tr(MV)=-\tr(U^2)=:R,\\
 \tr V&=\sum_{a,c}p_a^2 H_{ac}^2
 \le \tr(MD^2)=\tau\|D\|_F^2.
\end{align*}
The last equality uses $M_{xx}=\tau$ in the vertex basis, to which we now return.

Apply Lemma~\ref{lem:schur} to the columns of $Q$ and $QH$, with block Gram
matrix $\left(\begin{smallmatrix}M&U\\ U^{\trans}&V\end{smallmatrix}\right)$.
Since $M\circ M=M+\rho I$ and $\tr(U^2)=-R$, we obtain
\[
 0\le R+\rho\tr V+2\left(-R+(\tau-1)\sum_x U_{xx}^2
                    -\sum_{(x,y)\in\Nset}U_{xy}U_{yx}\right).
\]
As $U_{xx}^2\le\tau V_{xx}$ by Cauchy--Schwarz and $\tau>1$,
\[
 R+2\sum_{(x,y)\in\Nset}U_{xy}U_{yx}\le 3\rho\tr V .
\]
On $\Nset$ we have $E_{xy}=T_{xy}+U_{xy}$. Symmetry of $T$ gives
\[
 T_{xy}^2+(T_{xy}+U_{xy}+U_{yx})^2
 =E_{xy}^2+E_{yx}^2+2U_{xy}U_{yx}.
\]
Summing over $\Nset$ and using $2\|E\|_F^2\le R$ and the bounds above gives
\[
 \sum_{(x,y)\in\Nset}T_{xy}^2
 \le2\|E\|_F^2+2\sum_{(x,y)\in\Nset}U_{xy}U_{yx}
 \le3\rho\tr V\le3\tau^3\|D\|_F^2.\qedhere
\]
\end{proof}

\subsection{Weights on vertex sequences}
For each coordinate vector $e_i$ set
\[
 D_i=\operatorname{diag}(Qe_i),\qquad T_i=QD_iQ,\qquad
 (T_i)_{xy}=\sum_j Q_{ij}Q_{xj}Q_{yj}.
\]
Thus $T_i e_x=T_x e_i$ and $\sum_i D_iMD_i=M\circ M$.
Put $B=Q(M+\rho I)^{1/2}$, a product of commuting positive definite
matrices. Then
\begin{equation}\label{eq:mass}
 \sum_i T_i^2=Q(M+\rho I)Q=B^2,\qquad
 W:=\tr B^2=\langle M,M\circ M\rangle=2m+n\tau^3 .
\end{equation}
For vertex sequences $\sigma=(z_1,\ldots,z_\ell)$, allowing repetitions,
define
\[
 T_\sigma=T_{z_1}B^{-1}T_{z_2}\cdots B^{-1}T_{z_\ell},
 \qquad T_{(i)}=T_i,\qquad T_\varnothing=B .
\]
For $\ell\ge0$ put $w(\sigma)=\|T_\sigma\|_F^2$ and
$(S_\ell)_{xy}=\sum_{|\sigma|=\ell}(T_\sigma)_{xy}^2$.

Reversing $\sigma$ transposes $T_\sigma$, so $S_\ell$ is symmetric.

\begin{lemma}\label{lem:sequences}
The sequences of any length $L\ge0$ have total weight $W$.
For $1\le a<c\le L$, those with $z_a=x$ and $z_c=y$ have total weight
$(S_{c-a+1})_{xy}$. Moreover, for every $\ell\ge1$,
\[
 0\preceq S_0-S_\ell\preceq\ell(S_0-S_1).
\]
\end{lemma}
\begin{proof}[\normalfont\bfseries Proof]
Since $T_{i\sigma}=T_iB^{-1}T_\sigma$ even for $\sigma=\varnothing$,
\eqref{eq:mass} gives
\[
 \sum_i w(i\sigma)=
 \tr\left(T_\sigma^{\trans}B^{-1}\Big(\sum_iT_i^2\Big)B^{-1}T_\sigma\right)
 =w(\sigma)=\sum_i w(\sigma i),
\]
where the last equality follows by reversal. Thus summing out either
end preserves weight, giving total weight $w(\varnothing)=W$.
Sum out the positions outside $[a,c]$. For each intervening sequence
$\sigma$, possibly empty, $T_xe_i=T_ie_x$ gives
\[
 (T_{x\sigma y})_{ij}
 =(T_xe_i)^{\trans}B^{-1}T_\sigma B^{-1}(T_ye_j)
 =(T_{i\sigma j})_{xy}.
\]
Squaring and summing over $i,j,\sigma$ proves the second assertion.

On real symmetric matrices put
\[
 (Y,Z)_B=\tr(BYBZ),\qquad
 \mathcal K(Y)=B^{-1}\Big(\sum_i T_iYT_i\Big)B^{-1}.
\]
The map $Y\mapsto B^{1/2}YB^{1/2}$ identifies $(\cdot,\cdot)_B$ with
the Frobenius inner product. Moreover, $\mathcal K$ is self-adjoint since
$(Y,\mathcal K(Z))_B=\sum_i\tr(YT_iZT_i)$. It preserves order and
fixes $I$ by \eqref{eq:mass}. For an eigenmatrix $Y$ of operator norm
one, applying $\mathcal K$ to $-I\preceq Y\preceq I$ shows that the
eigenvalue lies in $[-1,1]$.

Starting with $T_\varnothing=B$ and using $T_{i\sigma}=T_iB^{-1}T_\sigma$
at each step gives
$B\mathcal K^\ell(Y)B=\sum_{|\sigma|=\ell}T_\sigma YT_\sigma^{\trans}$.
For $D=\operatorname{diag}(u)$ this yields
\[
 (D,\mathcal K^\ell(D))_B
 =\sum_{|\sigma|=\ell}\tr(DT_\sigma DT_\sigma^{\trans})
 =u^{\trans}S_\ell u .
\]
Expanding $D$ in an orthonormal eigenbasis of $\mathcal K$ for
$(\cdot,\cdot)_B$ and using $0\le1-z^\ell\le\ell(1-z)$ for each
eigenvalue $z$ proves the matrix inequality.
\end{proof}

\begin{proof}[\normalfont\bfseries Proof of Theorem~\ref{thm:lower}\ref{part:spectral}]
Let $\Delta_\ell=W-\langle A,S_\ell\rangle$. By Lemma~\ref{lem:sequences}
this is the sum of the entries of $S_\ell$ on the diagonal and on
$\Nset$. Since $\|D_i\|_F^2=M_{ii}=\tau$, Lemma~\ref{lem:nonedge} gives
\[
 W-\langle M,S_1\rangle
 =\sum_{(x,y)\in\Nset}(S_1)_{xy}-(\tau-1)\tr S_1
 \le\sum_i 3\tau^3\|D_i\|_F^2=3n\tau^4.
\]
Also $(S_0)_{xx}=B_{xx}^2\le M_{xx}(M+\rho I)_{xx}=\tau^3$ by
Cauchy--Schwarz. Taking inner products of the matrix inequality in
Lemma~\ref{lem:sequences} with $I$ and $M$, both positive semidefinite,
and using $\Delta_0\ge0$ gives,
for $\ell\ge1$,
\begin{align*}
 \Delta_\ell
 &=\Delta_0+\langle M,S_0-S_\ell\rangle-\tau\tr(S_0-S_\ell)\\
 &\le\ell\big(\Delta_0+\langle M,S_0-S_1\rangle\big)
 =\ell\big(W-\langle M,S_1\rangle+\tau\tr S_0\big)
 \le4\ell n\tau^4.
\end{align*}

Every sequence of length $2k$ has at least $k$ bad pairs. Otherwise,
deleting one position from each bad pair leaves at least $k$ distinct
pairwise adjacent vertices. By Lemma~\ref{lem:sequences}, the weight
of sequences with a bad pair at $a<c$ is $\Delta_{c-a+1}$. Hence
\[
 kW\le\sum_{1\le a<c\le2k}\Delta_{c-a+1}
 \le\binom{2k}{2}\,8kn\tau^4 .
\]
Since $W\ge n\av$, letting $\tau\downarrow|\lambda_{\min}(G)|$ gives
$\av\le8k(2k-1)|\lambda_{\min}(G)|^4\le16k^2|\lambda_{\min}(G)|^4$.
\end{proof}

The bound in Theorem~\ref{thm:lower}\ref{part:spectral} is independent
of the order of $G$. For fixed $k$, Nikiforov~\cite{Nik} proved
$|\lambda_{\min}(G)|=\Omega_k(\av^{\,k-1}/n^{k-2})$, which is stronger
when $\av=\Theta(n)$. Yip~\cite{Yip} proved
$n|\lambda_{\min}(G)|=\Omega_k(m^{0.614})$. In the same variables,
part~\ref{part:spectral} gives, for $m>0$,
\[
 n|\lambda_{\min}(G)|=\Omega\left(
 \frac{m^{5/8}}{\sqrt{k}}\left(\frac{n^2}{m}\right)^{3/8}\right).
\]

\subsection{Clique numbers at a prescribed spectral scale}\label{sec:clique-scale}

For fixed $L\ge1$, Balla, Hambardzumyan and Tomon~\cite{BHT} showed
that $|\lambda_{\min}|\le L$ forces a clique of order $\Omega_L(\av)$.
Under the same hypothesis, Yang and Koolen~\cite{YK} found such a clique
through every vertex of a connected regular graph of sufficiently large
degree. Koolen, Cao and Yang~\cite{KCY} survey related results for
graphs with fixed least eigenvalue. We now allow the magnitude of the
least eigenvalue to grow as a power of $\av$.

\begin{proof}[\normalfont\bfseries Proof of Proposition~\ref{prop:clique-scale}]
If $|\lambda_{\min}(G)|\le D\av^\gamma$ for a fixed $D>0$, then
\eqref{eq:clique-bound} gives
$\omega(G)\ge (6D^2)^{-1}\av^{1/2-2\gamma}$ for $\av>0$.
This proves part~\ref{case:small}.

For the other two parts we use the notation of
Sections~\ref{sec:construction} and~\ref{sec:interpolation}.
For each $r\ge9$ put $s=\lfloor\sqrt{6r}\rfloor$. For every sufficiently
large power $q$ of two, choose $C,P,\mathcal A$ as in the proof of
Proposition~\ref{prop:examples}. Thus $B=q^r$, $|\mathcal A|=q^{r-s}$ and
$\omega(G(\mathcal A))<M_r$ by \eqref{eq:clique-constant}. Keep the maps
$C,P$ fixed as we vary the set of slopes. By \eqref{eq:slope-parameters}
and Lemma~\ref{lem:matching-spectrum}, for every nonempty $\mathcal T\subseteq E$
the graph $G(\mathcal T)$ is regular with
\[
 d=|\mathcal T|B^2-1,\qquad
 B-1\le|\lambda_{\min}(G(\mathcal T))|\le 2B+1.
\]

First suppose $1/3<\gamma<1/2$. Fix $r$ sufficiently large that
$0<1/\gamma-2<1-s/r$. Choose any
$\lfloor B^{1/\gamma-2}\rfloor$ slopes from $\mathcal A$, which is possible
since $|\mathcal A|=B^{1-s/r}$. Thus $d\sim B^{1/\gamma}$ as $q\to\infty$ and
$|\lambda_{\min}|=\Theta(d^\gamma)$. The resulting graph is an induced subgraph of $G(\mathcal A)$, so
its clique number is less than $M_r$. Since $r$ depends only on
$\gamma$, this proves part~\ref{case:large}.

At $\gamma=1/3$, taking a subset of $\mathcal A$ no longer suffices
for fixed $r$, since $|\mathcal A|/B=q^{-s}$. We restore all $B$ slopes.
Now $d=B^3-1$ and
$|\lambda_{\min}(G(E))|=\Theta(d^{1/3})$ with absolute constants.
To control the clique number, observe that for each $a\in E$ the map
\[
 (t,u,v,c)\longmapsto(t+a,u,v,c)
\]
is an automorphism of $G(E)$. Indeed, \eqref{eq:same-slope} is independent
of $t$, and \eqref{eq:cross-slope} depends on $t,t'$ only through
$t+t'$, unchanged by translation in characteristic two.
Hence $G(\mathcal A+a)$ is isomorphic to $G(\mathcal A)$ for every $a$.
A vertex of slope $t$ lies in $G(\mathcal A+a)$ exactly when
$a\in t-\mathcal A$. Counting the vertices of any clique $K$ in $G(E)$
over all $B$ translates therefore gives
\[
 |\mathcal A|\,|K|
 =\sum_{a\in E}|K\cap V(G(\mathcal A+a))|
 \le B M_r,\qquad \omega(G(E))\le M_rq^s.
\]

There is also a clique of order $q$. Let $e_1$ be the first coordinate
vector in the fixed basis. Since $C$ contains only square-free monomials,
$C(ae_1)=0$ for every $a\in F$. The vertices $(ae_1,0,0,0)$, $a\in F$,
are pairwise adjacent by \eqref{eq:cross-slope}. Indeed, for two
distinct vertices we have $S\in Fe_1$, $z=0$, $W=P(0)=0$ and
$\Gamma_S(0)=0$, so the matching equation holds.

Finally let $r\to\infty$, choosing for each $r$ a power of two
$q\ge\max\{M_r,2^r\}$ large enough for Proposition~\ref{prop:examples}.
Then $q\le\omega(G(E))\le q^{s+1}$ and $d=q^{3r}-1\ge q^{3r-1}$. Hence
\[
 0\le\frac{\log\omega(G(E))}{\log d}
 \le\frac{s+1}{3r-1}\longrightarrow0.
\]
This proves part~\ref{case:endpoint}.
\end{proof}

For any $p<3$, choose $1/3<\gamma<1/2$ with $p\gamma<1$.
By Proposition~\ref{prop:clique-scale}\ref{case:large}, there is a
sequence of $K_k$-free graphs for some fixed $k$ with
$\av/|\lambda_{\min}|^p\to\infty$. Thus the exponent $4$ in
Theorem~\ref{thm:lower}\ref{part:spectral} cannot be replaced by any exponent below $3$,
even if the implicit constant may depend on $k$.

\section{From least eigenvalues to cuts}\label{sec:transfer}
Write $R(G)$ for the maximum average degree of a nonempty induced
subgraph, with $R(\varnothing)=0$. For each nonempty induced subgraph
$G'$ of $G$, interlacing gives $|\lambda_{\min}(G')|\le|\lambda_{\min}(G)|$
since both least eigenvalues are nonpositive. Also $\sur(G')\le\sur(G)$,
as extending an optimal cut by independent fair choices cuts each
remaining edge with probability $1/2$.

\begin{lemma}\label{lem:transfer}
Let $p>1$ and $C\ge1$. Suppose $G$ has $m\ge1$ edges and every nonempty
induced subgraph $G'$ of $G$ satisfies
$\av(G')\le C|\lambda_{\min}(G')|^p$. Then
\[
 \sur(G)=\Omega_p\left(\frac{m}{C^{1/p}R(G)^{1-1/p}}\right).
\]
\end{lemma}

\begin{proof}[\normalfont\bfseries Proof]
Put $\beta=1-1/p$. Choose an induced subgraph $F$ with at least one
edge maximizing $e(F)/R(F)^\beta$. Write $M=e(F)$ and $R=R(F)$.
Every induced subgraph $G'$ of $F$ satisfies
\[
 e(G')\le M\left(\frac{R(G')}{R}\right)^\beta,
\]
trivially if $e(G')=0$. For nonempty $G'$, applying the hypothesis
to an induced subgraph attaining $R(G')$ and using interlacing gives
$R(G')\le C|\lambda_{\min}(G')|^p$.

Set $t=(4^{-1/\beta}R/C)^{1/p}$. Following Janzer, Tomon and
Yip~\cite{JTY}, minimize $f(x)=x^{\trans}(A_F+tI)x$ on $[-1,1]^{V(F)}$,
where $A_F$ is the adjacency matrix of $F$. For a minimizer $x$ put
$X=\{v:|x_v|=1\}$ and $Y=V(F)\setminus X$.
The form $-x^{\trans}A_Fx$ is affine in each coordinate, so it attains
its maximum on the cube at a sign vector. Thus $f(x)\le f(0)=0$ and
\eqref{eq:spectral-cut} give
\[
 t|X|\le t\|x\|_2^2\le -x^{\trans}A_Fx\le4\sur(F).
\]
Thus $e(F[X])\le R|X|/2\le2R\sur(F)/t$. For any $z$ supported on $Y$,
both $x\pm\epsilon z$ are feasible for small $\epsilon>0$, so
\[
 2\epsilon^2z^{\trans}(A_F+tI)z
 =f(x+\epsilon z)+f(x-\epsilon z)-2f(x)\ge0 .
\]
If $Y\ne\varnothing$, then $A_{F[Y]}+tI\succeq0$ and
$|\lambda_{\min}(F[Y])|\le t$. Thus $R(F[Y])\le Ct^p=4^{-1/\beta}R$,
trivially also for $Y=\varnothing$. The choice of $F$ now gives $e(F[Y])\le M/4$.
The cut $(X,Y)$ therefore gives
\[
 M/2+\sur(F)\ge 3M/4-2R\sur(F)/t .
\]
Since $R\ge1$ and $t\le R$, the choice of $F$ yields
\[
 \sur(G)\ge\sur(F)\ge\frac{Mt}{12R}
 =\frac{4^{-1/(p-1)}}{12C^{1/p}}\,\frac{M}{R^\beta}
 \ge\frac{4^{-1/(p-1)}}{12C^{1/p}}\,\frac{m}{R(G)^\beta}.\qedhere
\]
\end{proof}

Conversely, suppose that for fixed $p>1$ and $c>0$ every graph $G$
with $m>0$ edges in a hereditary class satisfies
$\sur(G)\ge c\,m/R(G)^{1-1/p}$. Take an induced
subgraph $F$ of order $h$ with $\av(F)=R(F)=R(G)$. By
\eqref{eq:spectral-cut} and interlacing,
$chR(G)^{1/p}/2\le\sur(F)\le h|\lambda_{\min}(G)|/4$.
Thus $\av(G)\le R(G)\le(|\lambda_{\min}(G)|/(2c))^p$.

\begin{proof}[\normalfont\bfseries Proof of Theorem~\ref{thm:lower}\ref{part:surplus}]
The case $m=0$ is immediate. Put $R=R(G)$ for $m>0$.
By part~\ref{part:spectral}, every
nonempty induced subgraph satisfies the hypothesis of Lemma~\ref{lem:transfer}
with $p=4$ and $C=16k^2$. Its proof gives
\begin{equation}\label{eq:sparse}
 \sur(G)\ge\frac{4^{-1/3}}{24}\,\frac{m}{\sqrt{k}\,R^{3/4}} .
\end{equation}
Take an induced subgraph $F$ of average degree $R$ and order $h$.
Since $R<h=2e(F)/R\le2m/R$, we have $R\le\sqrt{2m}$, so
\eqref{eq:sparse} gives $\sur(G)=\Omega(m^{5/8}/\sqrt{k})$.
On the other hand, Theorem~\ref{thm:gjs} gives, for some $c_k>0$,
\[
 \sur(G)\ge\sur(F)\ge c_k\frac{R^{k-1}}{h^{k-3}}
 \ge\frac{c_k}{2^{k-3}}\frac{R^{2k-4}}{m^{k-3}} .
\]
Multiplying the cube of this bound by the $8(k-2)$th power of
\eqref{eq:sparse} eliminates $R$ since
$-\tfrac34\cdot8(k-2)+3(2k-4)=0$, giving
\[
 \sur(G)^{8k-13}=\Omega_k\big(m^{8(k-2)-3(k-3)}\big)
 =\Omega_k\big(m^{5k-7}\big).\qedhere
\]
\end{proof}

Does every $K_k$-free graph satisfy $\av=O_k(|\lambda_{\min}|^3)$?
By Lemma~\ref{lem:transfer} and $R(G)\le\sqrt{2m}$ this would give
$\sur(G)=\Omega_k(m^{2/3})$, hence $\alpha_*=2/3$ by
Theorem~\ref{thm:upper}. In the other direction, can one attain
$\sur(G)=O(m^{2/3})$ for $K_k$-free graphs with $m\to\infty$ and fixed $k$?

\begin{conjecture}[Carlson, Kolla, Li, Mani, Sudakov and Trevisan~\cite{Carlson}]\label{conj:degenerate}
For every fixed $H$ and every $d\ge1$, each $d$-degenerate $H$-free
graph with $m\ge1$ edges has surplus $\Omega_H(m/\sqrt d)$.
\end{conjecture}

\begin{remark}\label{rem:degenerate}
Each graph $G_q$ in Proposition~\ref{prop:examples} is $d_q$-regular,
hence $d_q$-degenerate. For fixed $r,s$ we have
$\sur(G_q)/e(G_q)=\Theta(B/d_q)=\Theta(d_q^{-(2r-s)/(3r-s)})$
as $q\to\infty$. Since $(2r-s)/(3r-s)>1/2$ and the clique number is
bounded independently of $q$, these graphs disprove Conjecture~\ref{conj:degenerate}.
Moreover, the exponent $(2r-s)/(3r-s)$ tends to $2/3$ as
$r\to\infty$ with $s=\lfloor\sqrt{6r}\rfloor$.

In a $d$-degenerate graph, successive deletion of vertices of degree at
most $d$ in each induced subgraph gives $R(G)\le2d$. Hence
\eqref{eq:sparse} gives $\sur(G)=\Omega(m/(\sqrt k\,d^{3/4}))$ for
$K_k$-free graphs. For $k\ge6$, this improves the bound
$\Omega_k(m/d^{1-1/(k-1)})$ proved by Glock, Janzer and
Sudakov~\cite{GJS} for this class of graphs.
\end{remark}

\section{Negative values of cosine sums}\label{sec:cosine}

The symmetry in Lemma~\ref{lem:schur} has an analogue on the circle.
By permuting three points whose sum is zero, we bound the overlap of
a cosine sum with certain odd functions. If the sum never takes a
sufficiently negative value, two applications of this bound give an
analytic approximation that contradicts Parseval's identity.

\subsection{Conjugate functions}

On $\T=\R/(2\pi\Z)$ we use Haar probability measure and write
\[
 \widehat X(r)=\int_\T X(x)e^{-irx}\,dx,\qquad
 (F*X)(x)=\int_\T F(x-y)X(y)\,dy .
\]
For real functions put $X_\pm=\max\{\pm X,0\}$ and
$\langle X,Y\rangle=\int_\T XY$. The Hilbert transform $\mathcal H$, with multiplier
$-i\operatorname{sgn}(r)$ and $\operatorname{sgn}(0)=0$, contracts $L^2$
norms and takes real even functions to real odd functions.

For real Lipschitz $X$, the function $X+i\mathcal H X$ extends
analytically to the disk and continuously to its closure. Indeed, its
negative Fourier coefficients vanish, and the series converges absolutely
since $\sum_{r\ne0}|\widehat X(r)|\le\|X'\|_2(\sum_{r\ne0}r^{-2})^{1/2}$
by Parseval and Cauchy--Schwarz.

Davis~\cite{Davis} studied Kolmogorov's weak type $(1,1)$ inequality
for conjugate functions. We use the following integrated estimate.

\begin{lemma}\label{lem:cos-truncation}
For real Lipschitz $X$ on $\T$ and $a>0$,
$\int_\T\min\{(\mathcal H X)^2,a^2\}\le4a\|X\|_1$.
\end{lemma}
\begin{proof}[\normalfont\bfseries Proof]
For $X\ge0$ let $g$ extend $X+i\mathcal H X$. By the minimum principle
$\operatorname{Re}g\ge0$, so $|a+g|\ge a$ and
\[
 2\operatorname{Re}\frac{g}{a+g}
 =1+\frac{|g|^2-a^2}{|a+g|^2}\ge\min\{1,|g|^2/a^2\}.
\]
Since $|\mathcal H X|\le|g|$ on the circle and $g(0)=\int_\T X$,
the mean value property bounds the integral in the lemma by
$2a^2g(0)/(a+g(0))\le2a\int_\T X$. Apply this to $X_+$ and $X_-$
and use $\min\{|v-w|,a\}^2\le2\min\{|v|,a\}^2+2\min\{|w|,a\}^2$.
\end{proof}

\subsection{A weighted estimate}

We allow small coefficient losses to accommodate Fej\'er averaging.

\begin{proposition}\label{prop:cos-tail}
There are absolute constants $\delta,c>0$ with the following property.
Let $S$ be a set of $s\ge1$ positive integers and put
$f_w(x)=\sum_{a\in S}w_a\cos(ax)$. If $0\le w_a\le1$ and
$\sum_{a\in S}(1-w_a)\le\delta s$, then for every $t\ge0$,
\[
 \frac{t\|f_w\|_1^2}{s}+\int_\T\big((f_w)_--t\big)_+\ge c.
\]
\end{proposition}

\begin{proof}[\normalfont\bfseries Proof]
Take $\delta=\eta=10^{-6}$ and $c=\eta^5/4$. Suppose the left-hand
side is less than $c$. Put
\[
 F=2f_w,\quad N=2s,\quad \ell=\|F\|_1,\quad
 h=2t,\quad u=(F_--h)_+,\quad D=\sqrt{\eta N}.
\]
As $\widehat F(\pm a)=w_a$, we have $\ell\ge\max_a w_a\ge1-\eta$.
Since $h\ell^2/N=4t\|f_w\|_1^2/s$ and $1-w_a^2\le2(1-w_a)$, our
assumption gives
\begin{equation}\label{eq:small-budget}
 h\ell^2<\eta^5N,\qquad \|u\|_1<2c<\eta,\qquad
 (1-2\eta)N\le\|F\|_2^2=2\sum_{a\in S}w_a^2\le N .
\end{equation}

To control the overlap of $F$ with odd functions, define a seminorm
$E$ on real $L^2(\T)$ by
\[
 E(X)^2=\|X\|_2^2-\langle X,F*X\rangle
       =\sum_{r\in\Z}(1-\widehat F(r))|\widehat X(r)|^2 .
\]
Since $0\le\widehat F\le1$, we have $E(\mathcal H X)\le E(X)\le\|X\|_2$
and
\begin{equation}\label{eq:almost-idempotent}
 \|F*F-F\|_2^2\le E(F)^2=2\sum_{a\in S}w_a^2(1-w_a)\le D^2 .
\end{equation}
Replacing $X$ by $|X|$ can only increase the quadratic form with
nonnegative kernel $(F+h+u)(x-y)$. The constant term increases by at
most $h\|X\|_1^2$, and Young's inequality bounds each term involving
$u$ by $\|u\|_1\|X\|_2^2$ in absolute value. Thus
\begin{equation}\label{eq:abs-value}
 E(|X|)^2\le E(X)^2+h\|X\|_1^2+2\|u\|_1\|X\|_2^2 .
\end{equation}

\reservepaperlines{7}
We claim that every real odd $Y$ satisfying
\[
 \|Y\|_2\le\sqrt N,\qquad h\|Y\|_1^2\le D^2,\qquad E(Y)\le6D
\]
obeys
\begin{equation}\label{eq:odd}
 \big\|\min\{|F|,|Y|\}\big\|_2\le15D .
\end{equation}
The odd part $J=(|F+Y|-|F-Y|)/2$ of $|F+Y|$ satisfies
$|J|=\min\{|F|,|Y|\}$. Write $J=Fv$ with $v=0$ where $F=0$, so $v$
is odd and $|v|\le1$. Convolution by $F$ preserves parity, so even
and odd functions are orthogonal for both $E^2$ and the $L^2$ inner
product. By \eqref{eq:abs-value},
\[
 E(J)^2\le E(|F+Y|)^2
 \le E(F)^2+E(Y)^2+2h(\ell^2+\|Y\|_1^2)+4N\|u\|_1\le45D^2 .
\]

Take independent uniform $x,y\in\T$ and put $z=-x-y$. By translation
and reflection invariance, any two coordinates are independent and
uniform. As they determine the third, the law is symmetric. Following
a related idea of Correia~\cite{Correia} and Shankar~\cite{ShankarQuarter},
consider
\[
 I=\tfrac13\mathbb E\big[F(x)F(y)F(z)(v(x)+v(y)+v(z))^2\big].
\]
Conditioning on $x$ gives $\mathbb E[F(y)F(z)\mid x]=(F*F)(x)$.
In the mixed terms, reflecting $y$ gives
$\mathbb E[J(x)J(y)F(z)]=-\langle J,F*J\rangle$ by oddness. Hence
\begin{align*}
 I&=\int_\T Fv^2(F*F)-2\langle J,F*J\rangle\\
  &=-\|J\|_2^2+2E(J)^2+\int_\T Fv^2(F*F-F).
\end{align*}
The last term has absolute value at most $D\|J\|_2$ by
\eqref{eq:almost-idempotent} and $|Fv^2|\le|J|$. Summing over the
three possible positions of a negative factor and using $|v|\le1$ gives
\[
 I\ge-9\mathbb E\big[F_-(x)|F(y)F(z)|\big]
 \ge-9\big(h\ell^2+\|u\|_1\|F\|_2^2\big)\ge-18D^2,
\]
since $F_-\le h+u$ and $\mathbb E[|F(y)F(z)|\mid x]\le\|F\|_2^2$
by Cauchy--Schwarz. Thus $\|J\|_2^2\le108D^2+D\|J\|_2$, which implies
\eqref{eq:odd}.

We now construct two odd functions to which \eqref{eq:odd} applies.
Set $X_0=F$ and, for $j=1,2$, define
\[
 t_j=\eta^jN/\ell,\quad Y_j=\mathcal H X_{j-1},\quad
 C_j=\operatorname{sgn}(Y_j)(|Y_j|-t_j)_+,\quad X_j=|C_j|.
\]
Each $X_j$ is even, each $C_j$ is odd and $\|C_j\|_2\le\|Y_j\|_2\le\|X_{j-1}\|_2\le\sqrt N$.
Since $X_j\le Y_j^2/t_j$, we have $\|X_j\|_1\le\eta^{-j}\ell$ and
$h\|C_j\|_1^2\le\eta^{5-2j}N\le D^2$. Both $F$ and $Y_1$ are trigonometric
polynomials, so $X_0,X_1$ are Lipschitz. Lemma~\ref{lem:cos-truncation}
gives
\begin{equation}\label{eq:trunc-cost}
 \|Y_j-C_j\|_2^2=\int_\T\min\{Y_j^2,t_j^2\}
 \le4t_j\|X_{j-1}\|_1\le4D^2.
\end{equation}
Thus $E(C_j)\le E(X_{j-1})+2D$. It follows that $E(C_1)\le3D$,
$E(X_1)^2\le(9+1+2)D^2$ by \eqref{eq:abs-value}, and
$E(C_2)\le(\sqrt{12}+2)D\le6D$. Both $C_1$ and $C_2$ therefore satisfy
the hypotheses of \eqref{eq:odd}, giving
\begin{equation}\label{eq:overlap}
 \big\|\min\{|F|,|C_j|\}\big\|_2\le15D\qquad(j=1,2).
\end{equation}

We use \eqref{eq:overlap} to approximate $F$ by the boundary values of
an analytic function. Write $T=t_1$, $U=Y_1$ and set
\[
 G=F+iU,\qquad Q=T+X_1+iY_2+u+i\mathcal H u .
\]
Both extend analytically to the disk and continuously to its closure,
since $F,X_1,u$ are Lipschitz. We have $\|\min\{|F|,T\}\|_2^2\le T\ell=D^2$
and $\|\mathcal H u\|_2^2\le\|u\|_2^2\le N\|u\|_1\le D^2$
since $0\le u\le|F|\le N$. In $Q$ write $Y_2=C_2+(Y_2-C_2)$. Subadditivity of $b\mapsto\min\{a,b\}$
for $a,b\ge0$, together with \eqref{eq:trunc-cost} and \eqref{eq:overlap},
gives
\[
 \big\|\min\{|F|,|Q|\}\big\|_2\le(1+15+15+2+1+1)D=35D .
\]
Since $h/T\le\eta^4/\ell<1$, we have $\operatorname{Re}Q=\max\{T,|U|\}+u
\ge F_-$. Thus on the circle
\[
 \operatorname{Re}(G+4Q)\ge F_++3\operatorname{Re}Q
 \ge\max\{3T,3|U|,|G|\},
\]
using $|G|\le F_++F_-+|U|$. The minimum principle gives
$\operatorname{Re}(G+4Q)\ge3T>0$ throughout the closed disk. Consequently
$B=G/(G+4Q)$ is analytic inside and continuous up to the boundary, where
\[
 |B|\le1,\qquad |UB|\le|G|/3,\qquad
 |F(1-B)|\le\min\{2|F|,4|Q|\}.
\]
Here we used $|B|\le1$, $1-B=4Q/(G+4Q)$ and $|F|\le|G+4Q|$.
Hence $\|F(1-B)\|_2\le4\|\min\{|F|,|Q|\}\|_2\le140D$.

The negative frequencies of $GB$ vanish by analyticity and uniform
radial convergence. Those of the real mean-zero function $F$ carry half
its squared $L^2$ norm. Since $\|G\|_2^2=2\|F\|_2^2$, Parseval gives
\[
 \frac{\|F\|_2}{\sqrt2}\le\|F-GB\|_2
 \le\|F(1-B)\|_2+\|UB\|_2
 \le140D+\frac{\sqrt2}{3}\|F\|_2 .
\]
By \eqref{eq:small-budget}, this forces
$\sqrt{1-2\eta}/(3\sqrt2)\le140\sqrt\eta$, impossible for $\eta=10^{-6}$.
\end{proof}

\begin{proof}[\normalfont\bfseries Proof of Theorem~\ref{thm:cos}]
Take $w_a=1$ and $t=K(S)$ in Proposition~\ref{prop:cos-tail}.
Since $f_S\ge-K(S)$, the integral vanishes. By \eqref{eq:L1} we obtain
$c|S|\le K(S)\|f_S\|_1^2\le4K(S)^3$.
\end{proof}

\subsection{Cuts in circulant graphs}
\begin{proof}[\normalfont\bfseries Proof of Corollary~\ref{cor:grid}]
For $p>2M$, the characters of $\Z/p\Z$ diagonalize the adjacency matrix
of $G_p$, giving least eigenvalue $-2K_p$. Thus \eqref{eq:spectral-cut}
gives $\sur(G_p)\le pK_p/2$. Choose a grid point $\theta$ with
$f_S(\theta)=-K_p$. Let $U$ be uniform on $\T$ and, conditional on $U$,
take independent signs $\xi_v$ with means $\cos(\theta v+U)$, well
defined modulo $p$. For $a\in S$,
\[
 \mathbb E[\xi_v\xi_{v+a}]
 =\int_\T\cos x\cos(x+\theta a)\,dx=\tfrac12\cos(\theta a).
\]
Each edge occurs once as $\{v,v+a\}$ since $p>2M$. Its expected
contribution to the surplus is $-\mathbb E[\xi_v\xi_{v+a}]/2$.
Summing gives $-pf_S(\theta)/4=pK_p/4$.

To estimate $K_p$, set $R=p-M$ and use the Fej\'er kernel
\[
 \Phi_R(x)=\frac1R\left|\sum_{\nu=0}^{R-1}e^{i\nu x}\right|^2
 =\sum_{|b|<R}(1-|b|/R)e^{ibx}.
\]
Since $M<R<p$, the weights $\Phi_R(x-x_j)/p$ are nonnegative and
sum to one by orthogonality. Moreover,
\[
 g(x)=\frac1p\sum_{j=0}^{p-1} f_S(x_j)\Phi_R(x-x_j)
 =\sum_{a\in S}(1-a/R)\cos(ax).
\]
Indeed, $|b|<R$ and $a\le M$ imply $|b|+a<p$, so the congruences
$b\equiv\pm a\pmod p$ force equality. Thus $g\ge-K_p$, and integration
gives $\|g\|_1\le L_p$ since $\int\Phi_R=1$. If $p\ge CM$ with
$C>2$ and $1/(C-1)\le\delta$, then every loss $a/R\le\delta$.
Proposition~\ref{prop:cos-tail} with $t=K_p$ gives
$cs\le K_p\|g\|_1^2\le K_pL_p^2\le4K_p^3$, since the grid mean of
$f_S$ is zero. The power bounds now follow from $\sur(G_p)\ge pK_p/4$.

Finally, for fixed $S$ let $H_n$ be the graph on $\{1,\ldots,n\}$
joining $i,j$ when $|i-j|\in S$. The sequence $a_n=\sur(H_n)$ is
superadditive. Indeed, combine optimal cuts on two consecutive
intervals and flip the second cut with probability $1/2$.
The joining edges give zero expected surplus. Since $a_n\le ns/2$,
Fekete's lemma gives convergence of $a_n/n$. For $p>2M$ the graph
$G_p$ adds exactly $\sum_{a\in S}a$ edges to $H_p$, since for each
$a$ the last $a$ vertices wrap around the interval. Adding one edge
changes the surplus by at most $1/2$. Hence $\sur(G_p)/p$ has the same
limit. Passing to the limit in the two cut bounds and using
$K_p\to K(S)$ by continuity proves the last assertion.
\end{proof}

\section*{Declaration on the Use of Generative AI}
\addcontentsline{toc}{section}{Declaration on the Use of Generative AI}
The author used AI to explore mathematical ideas and to develop and refine proofs.
It was also used to check mathematical arguments, review the literature and prepare the manuscript.
The author takes full responsibility for the content of this paper.

\phantomsection
\addcontentsline{toc}{section}{References}
\setlength{\bibsep}{6pt plus 1pt minus 0.5pt}

\end{document}